\pdfoutput=1 
\RequirePackage[l2tabu, orthodox]{nag} 

\documentclass{amsart}

\usepackage{amssymb, amsmath, amsthm}

\usepackage{leftindex}
\usepackage{ mathrsfs }

\usepackage[all,warning]{onlyamsmath} 

\usepackage[usenames,dvipsnames]{xcolor}
\usepackage[backref, colorlinks=true, citecolor=black, linkcolor=black, urlcolor=black]{hyperref}
\usepackage[alphabetic,backrefs,lite]{amsrefs}
\usepackage{amscd}   
\usepackage{fullpage}
\usepackage{colonequals}
\usepackage{enumerate}
\usepackage{tikz-cd} 
\usepackage[all,cmtip]{xy}
\usepackage{enumitem}
\usepackage{url}

\usepackage{bm}
\usepackage{comment}

\DeclareFontEncoding{OT2}{}{} 

\newtheorem{lemma}{Lemma}[section]
\newtheorem*{lemma*}{Lemma}
\newtheorem{corollary}[lemma]{Corollary}
\newtheorem{theorem}[lemma]{Theorem}
\newtheorem*{theorem*}{Theorem}

\newtheorem{claim*}{Claim}

\theoremstyle{remark}

\newtheorem*{remark*}{Remark}

\newcommand{\isom}{\overset{\sim}{\to}}

\DeclareMathOperator{\Lie}{Lie}

\DeclareMathOperator{\Ad}{Ad}

\numberwithin{equation}{section}
\numberwithin{table}{section}

\begin{document}

\begin{abstract}
    Springer's hypothesis relates Green functions of finite reductive groups to Fourier transforms of regular semisimple orbital functions evaluated on the nilpotent cone. This article studies an extension of this relationship to arbitrary elements of a reductive Lie algebra over a finite field. Under suitable hypotheses on the characteristic and field size, we derive an induction formula for the restriction of an orbital Fourier transform to the nilpotent cone. For an element $X=X_s+X_n$, the formula expresses this restriction through Deligne–Lusztig induction from the Levi subgroup determined by the centralizer of $X_s$. We also establish invariance under translation by rational central elements. Together, these statements reduce the orbital Fourier transform associated with $X$, on nilpotent arguments, to the corresponding transform associated with $X_n$ in the centralizer of $X_s$. The argument combines Letellier’s induction formula for orbital functions with the compatibility of Fourier transform and Deligne–Lusztig induction. When $X$ is regular semisimple, the centralizer is a maximal torus, and the resulting identity recovers the classical Springer formula with the appropriate normalization.
\end{abstract}

\title{A Generalization of Springer's Hypothesis}
\author{Wei-Hsuan Hsin}
\maketitle

\section{Introduction}

Let $k=\mathbb F_q$, where $q=p^m$, and let $G$ be a connected reductive group over $\overline{k}$, equipped with a $k$-structure and Frobenius endomorphism $F$. Write $\mathfrak g=\operatorname{Lie}(G)$ and let $\mathfrak g^{\operatorname{nil}}$ denote its nilpotent cone. We work under sufficiently large characteristic and field-size hypotheses for the centralizer and induction results used below. Fix a nondegenerate, $G$-invariant symmetric bilinear form $\langle\, ,\,\rangle:\mathfrak g\times\mathfrak g\longrightarrow\overline{k}$
defined over $k$, and a nontrivial additive character $\psi:k \to \overline{\mathbb Q}_{\ell}^{\,\times}$ for some prime $\ell\ne p.$
We use the normalized Fourier transform
$$ \mathcal F_{\mathfrak g}(f)(A)
=
q^{-\dim\mathfrak g/2}
\sum_{Y\in\mathfrak g^F}
f(Y)\psi(\langle Y,A\rangle). $$

Let $L$ be an $F$-stable Levi subgroup of a parabolic subgroup $P=LU$. Deligne–Lusztig induction $R_{L\subset P}^G$ is defined using compactly supported cohomology of the $\bar k$-variety $Y_U = \{g \in G \ |\ g^{-1}F(g) \in U\}$, see \cite{DL76}. The character formula, obtained independently by Lusztig and Digne--Michel, expresses its values in terms of two-variable Green functions, see \cite{DM91}*{12.2} and \cite{Lu86}. Letellier chooses compatible $F$-equivariant Springer isomorphisms $\sigma_G:\mathfrak g^{\operatorname{nil}} \isom G_{\operatorname{uni}}$, $\sigma_L = \sigma_G|_{\mathfrak l^{\operatorname{nil}}}:\mathfrak l^{\operatorname{nil}} \isom L_{\operatorname{uni}}$ to transport the two-variable Green functions to the Lie algebras and defines the Lie algebra analogue $R_{\mathfrak l}^{\mathfrak g}$, see \cite{Let05}*{3.2.13}. The essential compatibility with normalized Fourier transform is 
$$ \mathcal F_{\mathfrak g}R_{\mathfrak l}^{\mathfrak g}
=
\varepsilon_G\varepsilon_L
R_{\mathfrak l}^{\mathfrak g}\mathcal F_{\mathfrak l}, $$
where $\varepsilon_H = (-1)^{\operatorname{rk}_{\mathbb F_q}(H)}$ and $\operatorname{rk}_{\mathbb F_q}(H)$ is the $k$-rank of the reductive group $H$. This identity, known as Letellier's conjecture, holds under our standing hypotheses. Letellier established it in several cases; the remaining case does not arise, as explained in \cite{LHT26}*{Sec.~5}.

This article extends the regular semisimple orbital formula to arbitrary $X\in\mathfrak g^F$. Define
$$ \hat\iota_X^G(A) = (\mathcal F_{\mathfrak g}(\mathbf 1_{\Ad(G^F)X}))|_{\mathfrak g^{\operatorname{nil}}}(A) = q^{-\dim\mathfrak g/2} \sum_{Y\in(\operatorname{Ad}(G^F)X)} \psi(\langle Y,A\rangle), \qquad A\in(\mathfrak g^{\operatorname{nil}})^F. $$
Write the Jordan decomposition $X=X_s+X_n$ and set $L=Z_G(X_s)^\circ$, $\mathfrak l = \Lie L$. The main result of this article is
$$ \hat\iota_X^G
=
\varepsilon_G\varepsilon_L
R_{\mathfrak l}^{\mathfrak g}(\hat\iota_X^L)
=
\varepsilon_G\varepsilon_L
R_{\mathfrak l}^{\mathfrak g}(\hat\iota_{X_n}^L). $$
When $X$ is strongly regular semisimple, $L=T$ is a maximal torus and $\hat\iota_X^T(0)=q^{-\dim T/2}$. Consequently, our formula becomes
$$ \hat\iota_X^G(A)
=
\varepsilon_G\varepsilon_T\,q^{-\dim T/2}
Q_T^G(\sigma_G(A)), $$
where $Q_T^G=(R_T^G\mathbf 1_{T^F})|_{G_{\mathrm{uni}}^F}$ is the usual Green function. This recovers Springer’s original hypothesis, see \cite{Kaz77} and \cite{Lu86}.

\section{Main Result}

We retain the notation of the introduction. Throughout, assume that $p$ satisfies $p >3(h(G)-1)$, where $h(G)$ is the maximum of the Coxeter numbers of the irreducible components of the root system. Under this assumption, $p$ is very good, and hence the centralizer $Z_G(X_s)$ of the semisimple element $X_s$ is connected. Also, assume that $q$ is sufficiently large for the comparison between geometric induction and Deligne–Lusztig induction in \cite{Let05}*{5.5.13–5.5.15} to hold for the groups involved.

\begin{remark*}
    The assumption that $p>3(h(G)-1)$ can be replaced by the assumption that $p$ is odd and very good for $G$, and Letellier's conjecture still holds. This result was recently obtained by Cheng-Chiang Tsai after a conversation with ChatGPT.
\end{remark*}

\begin{theorem}\label{first formula}
    Under the standing hypotheses, we have $\hat\iota_X^G = \varepsilon_G\varepsilon_L\, R_{\mathfrak l}^{\mathfrak g}(\hat\iota_{X}^L)$.
\end{theorem}

\begin{proof}
    Since $Z_G(X) = Z_L(X)$, by \cite{Let05}*{3.2.24} and Fourier--induction compatibility, we have 
    $$ \mathcal F_{\mathfrak g}(\mathbf 1_{\Ad(G^F)X}^{\mathfrak g}) = \mathcal F_{\mathfrak g}\mathbf R_{\mathfrak l}^{\mathfrak g}(\mathbf 1_{\Ad(L^F)X}^{\mathfrak l}) = \varepsilon_G\varepsilon_L\mathbf R_{\mathfrak l}^{\mathfrak g} \mathcal F_{\mathfrak l}(\mathbf 1_{\Ad(L^F)X}^{\mathfrak l}). $$
    As Letellier's induction commutes with the restriction to the nilpotent cones \cite{Let05}*{3.2.16}, we have
    \begin{align*}
        \hat\iota_X^G &= \mathcal F_{\mathfrak g}(\mathbf 1_{(\Ad(G^F)X)}^{\mathfrak g})|_{\mathfrak g^{\text{nil}}} \\
        &= \varepsilon_G\varepsilon_L (\mathbf R_{\mathfrak l}^{\mathfrak g} \mathcal F_{\mathfrak l}(\mathbf 1_{(\Ad(L^F)X)}^{\mathfrak l}))|_{\mathfrak g^{\text{nil}}} \\
        &= \varepsilon_G\varepsilon_L\mathbf R_{\mathfrak l}^{\mathfrak g} (\mathcal F_{\mathfrak l}(\mathbf 1_{(\Ad(L^F)X)}^{\mathfrak l})|_{\mathfrak l^{\text{nil}}})\\
        &= \varepsilon_G\varepsilon_L\mathbf R_{\mathfrak l}^{\mathfrak g} (\hat\iota_X^{L}),
    \end{align*}
    as desired.
\end{proof}

\begin{lemma}\label{second formula}
    For $Z \in \mathfrak z(\mathfrak g)^F$, $\hat\iota_{X+Z}^G = \hat\iota_X^G$.
\end{lemma}

\begin{proof}
    For $A \in (\mathfrak g^{\text{nil}})^F$, we have $\langle A, Z\rangle = 0$. So
    $$ \hat\iota_{X+Z}^G(A) = q^{-\dim \mathfrak g/2}\sum_{X' \in \Ad(G^F)X} \psi(\langle X' + Z, A\rangle) = q^{-\dim \mathfrak g/2}\sum_{X' \in \Ad(G^F)X} \psi(\langle X', A\rangle) = \hat\iota_{X}^G(A), $$
    as desired.
\end{proof}

\begin{corollary}
    $\hat\iota_X^G = \varepsilon_G\varepsilon_L\,
R_{\mathfrak l}^{\mathfrak g}(\hat\iota_{X_n}^L)$.
\end{corollary}

\begin{proof}
    Since $X_s \in \mathfrak z(\mathfrak l)^F$, the assertion follows from Theorem~\ref{first formula} and Lemma~\ref{second formula}.
\end{proof}

\section*{Statement of the use of AI}

I acknowledge the use of ChatGPT for improving the English exposition of this manuscript.

\bibliographystyle{plainurl}
\bibliography{bibtex}

\end{document}